\documentclass[12pt]{article}
\usepackage[T1]{fontenc}
\usepackage{lmodern}
\usepackage{amsmath,amssymb,amsthm,mathrsfs}
\usepackage{geometry}
\usepackage{microtype}
\usepackage{xcolor}
\usepackage{enumitem}
\usepackage[hidelinks]{hyperref}
\setlist[enumerate]{itemsep=2pt,topsep=4pt}
\newtheorem{theorem}{Theorem}[section]
\newtheorem{lemma}[theorem]{Lemma}
\newtheorem{proposition}[theorem]{Proposition}
\newtheorem{corollary}[theorem]{Corollary}
\theoremstyle{definition}

\theoremstyle{remark}
\newtheorem{remark}[theorem]{Remark}
\newcommand{\R}{\mathbb R}
\newcommand{\C}{\mathbb C}
\newcommand{\Sph}{\mathbb S}
\newcommand{\RP}{\mathbb{RP}}
\newcommand{\CP}{\mathbb{CP}}
\newcommand{\Span}{\operatorname{span}}
\newcommand{\rank}{\operatorname{rank}}
\newcommand{\Herm}{\operatorname{Herm}}
\newcommand{\tr}{\operatorname{tr}}

\title{Metric Dimensions of Real and Complex Projective Spaces}
\author{
Chenxi Lv, 
Yiming Lei\thanks{Corresponding author. Email address: leiyiming008@gmail.com.},
Xiaoyu Hu\\
\small College of Mathematical Sciences, Bohai University, Jinzhou, 121000, China
}
\date{}
\begin{document}
\maketitle

\begin{abstract}
Let $\beta(X)$ denote the metric dimension of a metric space $X$.
We study real and complex projective spaces with their standard
geodesic metrics. For real projective spaces, we prove that
$\beta(\RP^n)=2n$ for every $n\geq1$, give explicit metric bases,
and characterize resolving sets and bisectors. We also determine
the metric dimension of every open metric ball in $\RP^n$.
For complex projective spaces, we give a criterion for resolving
sets in terms of traceless Hermitian matrices and establish the
bounds $4n-2\alpha(n)+1\leq\beta(\CP^n)\leq4n-1$ for $n\geq1$,
where $\alpha(n)$ is the number of ones in the binary expansion
of $n$. In particular, the bounds agree when $n$ is a power
of two. Finally, we discuss the scope of some earlier results
concerning geometric spaces, metric manifolds and orbit spaces.
\end{abstract}


\section{Introduction}

Let $(X,d)$ be a metric space. A subset $A$ of $X$ is said to resolve $X$ if for any distinct points $x,y\in X$ there is a point $a\in A$ such that $d(x,a)\ne d(y,a)$. A resolving set of minimum cardinality is called a metric basis, and its cardinality is called the metric dimension of $X$, denoted by $\beta(X)$. Following Bau and Beardon~\cite{BauBeardon}, for distinct $p,q\in X$ we define the bisector of $p$ and $q$ by $B(p\mid q)=\{x\in X:d(x,p)=d(x,q)\}$. Thus $A$ resolves $X$ if and only if $A$ is not contained in any bisector.

Bau and Beardon~\cite{BauBeardon} determined the metric dimensions of Euclidean, hyperbolic and spherical spaces with their standard metrics. In particular, $\beta(\Sph^n)=n+1$. For projective spaces, distance coordinates are closely related to the absolute values of inner products. This is also the setting of real and complex phase retrieval; see, for example, Balan, Casazza and Edidin~\cite{BCE} and Conca, Edidin, Hering and Vinzant~\cite{ConcaEtAl}. We use unit vectors to represent projective points. This should be distinguished from the usual phase retrieval problem, in which the norm of the unknown vector is not prescribed.

For real projective spaces we prove that $\beta(\RP^n)=2n$ for every $n\geq1$. The proof gives metric bases represented by vectors on a moment curve. We also characterize resolving sets and metric bases of this size, determine the bisectors, and show that a small metric ball may have a smaller metric dimension than the whole projective space.

For complex projective spaces we express the resolving-set condition in terms of traceless Hermitian matrices. We then prove the general upper bound $\beta(\CP^n)\leq4n-1$ and show that resolving tuples of this size form an open dense set. Combining this result with a lower bound of Heinosaari, Mazzarella and Wolf~\cite{HMW}, we obtain
\[
4n-2\alpha(n)+1\leq\beta(\CP^n)\leq4n-1,
\]
where $\alpha(n)$ counts the ones in the binary expansion of $n$. These bounds agree when $n$ is a power of two. We indicate explicitly where the known result from pure-state tomography is used.

Heydarpour and Maghsoudi~\cite{HM14,HM15} studied geometric spaces and metric manifolds, and Heydarpour~\cite{Hey16} considered metric orbit spaces. Several statements in these works give or suggest the value $n+1$ for spaces of manifold dimension $n$. Our projective examples help to clarify the scope of these statements and the distinction between local geometry and global distances.

We first introduce the projective metrics. We then study real and complex projective spaces and compare our results with the earlier literature.

\section{Projective metrics}

The real projective space $\RP^n$ is the set of all one-dimensional subspaces of $\R^{n+1}$. Equivalently, let $\Sph^n=\{x\in\R^{n+1}:\|x\|=1\}$ and identify the vectors $x$ and $-x$. The projective point represented by $x$ is denoted by $[x]$. Throughout this paper $\RP^n$ is equipped with the quotient of the standard round metric on $\Sph^n$. Thus for unit vectors $x,y$,
\begin{equation}\label{eq:rpdist}
	d_{\RP^n}([x],[y])=\arccos |\langle x,y\rangle|.
\end{equation}
Indeed, the spherical distance between unit vectors $x$ and $y$ is $\arccos\langle x,y\rangle$, and the projective distance is the smaller of the spherical distances from $x$ to $y$ and $-y$.

The complex projective space $\CP^n$ consists of the one-dimensional complex subspaces of $\C^{n+1}$. We use the Fubini--Study distance normalized so that for unit vectors $x,y\in\C^{n+1}$,
\begin{equation}\label{eq:cpdist}
	d_{\CP^n}([x],[y])=\arccos |x^*y|.
\end{equation}
Multiplying either distance by a positive constant does not change the resolving sets or the metric dimension. For the complex case, the normalization in~\eqref{eq:cpdist} is also the standard one used in the pure-state interpretation; see~\cite{HughstonSalamon}.

\section{Real projective spaces}
\subsection{Metric dimension and metric bases}
We first give a condition for a set of projective points to resolve $\RP^n$. It reduces the question to orthogonal subspaces of $\R^{n+1}$.

\begin{theorem}[Resolving-set criterion]\label{thm:realcriterion}
Let $a_1,\ldots,a_m$ be unit vectors in $\R^{n+1}$, and let $A=\{[a_1],\ldots,[a_m]\}$. Then $A$ resolves $\RP^n$ if and only if, for every partition $\{1,\ldots,m\}=I\sqcup J$, there do not exist nonzero orthogonal vectors
\begin{equation}\label{eq:criterion}
u\in\Span\{a_i:i\in I\}^{\perp},\qquad
v\in\Span\{a_j:j\in J\}^{\perp}.
\end{equation}
For an empty set of indices, its span is understood to be $\{0\}$.
\end{theorem}
\begin{proof}
Suppose first that $A$ does not resolve $\RP^n$. Then there are distinct projective points $[x]$ and $[y]$, represented by unit vectors $x,y$, such that $d([x],[a_i])=d([y],[a_i])$ for every $i$. By~\eqref{eq:rpdist}, $|\langle x,a_i\rangle|=|\langle y,a_i\rangle|$. Therefore
\[
\langle x+y,a_i\rangle\langle x-y,a_i\rangle=0
\]
for every $i$. Let $I$ be the set of indices for which $\langle x+y,a_i\rangle=0$, and put the remaining indices in $J$. Set $u=x+y$ and $v=x-y$. Then $u$ and $v$ satisfy~\eqref{eq:criterion}. Moreover, neither vector is zero, since $[x]\ne[y]$, and $\langle u,v\rangle=\|x\|^2-\|y\|^2=0$.

Conversely, suppose that nonzero orthogonal vectors $u,v$ satisfy~\eqref{eq:criterion} for some partition. Put $c=(\|u\|^2+\|v\|^2)^{1/2}$ and define $x=(u+v)/c$ and $y=(u-v)/c$. The vectors $x,y$ have norm $1$. Since $u,v$ are nonzero, $x$ is neither $y$ nor $-y$, and hence $[x]\ne[y]$. For $i\in I$, we have $\langle u,a_i\rangle=0$, so $\langle x,a_i\rangle=-\langle y,a_i\rangle$. For $j\in J$, we have $\langle v,a_j\rangle=0$, so $\langle x,a_j\rangle=\langle y,a_j\rangle$. Consequently the two distinct projective points have equal distances to every point of $A$, and $A$ does not resolve $\RP^n$.
\end{proof}

We now determine the metric dimension. For the upper bound we give a fixed set of $2n$ points, rather than only an existence argument.

\begin{theorem}\label{thm:rpnumber}
For every integer $n\geq1$, the metric dimension of the standard real projective space is
\[
\beta(\RP^n)=2n.
\]
In particular, the $2n$ projective points represented by the vectors
\begin{equation}\label{eq:moment}
a_i=(1,i,i^2,\ldots,i^n),\qquad 1\leq i\leq2n,
\end{equation}
form a metric basis of $\RP^n$.
\end{theorem}
\begin{proof}
We first show that no set of $2n-1$ points resolves $\RP^n$. Take any $2n-1$ unit vectors $a_1,\ldots,a_{2n-1}$, and partition their indices into sets $I$ and $J$ with $|I|=n-1$ and $|J|=n$. Since $\dim\R^{n+1}=n+1$, the space $\Span\{a_i:i\in I\}^{\perp}$ has dimension at least $2$, and $\Span\{a_j:j\in J\}^{\perp}$ contains a nonzero vector $v$. We can choose a nonzero vector $u$ from the first orthogonal complement such that $u\perp v$. By Theorem~\ref{thm:realcriterion}, these points do not resolve $\RP^n$. A set with fewer points cannot resolve either, since it can be enlarged to a set of $2n-1$ points. Hence $\beta(\RP^n)\geq2n$.

We now consider the vectors in~\eqref{eq:moment}. Multiplying each by a nonzero scalar does not change its projective point, so we may normalize them to unit vectors. Any $n+1$ of these vectors are linearly independent, since the matrix formed by their coordinates is a Vandermonde matrix with distinct parameters.

Consider a partition of $\{1,\ldots,2n\}$ into $I$ and $J$. If one part has at least $n+1$ indices, the vectors indexed by that part span $\R^{n+1}$. Hence the corresponding orthogonal complement is zero, and the nonzero vectors required in~\eqref{eq:criterion} cannot exist.

It remains to consider $|I|=|J|=n$. Let
\[
f_I(t)=\prod_{i\in I}(t-i),\qquad f_J(t)=\prod_{j\in J}(t-j).
\]
Write the coefficients of these degree-$n$ polynomials, in increasing order of powers of $t$, as $u=(u_0,\ldots,u_n)$ and $v=(v_0,\ldots,v_n)$. Since $f_I(i)=0$ for every $i\in I$, the vector $u$ is orthogonal to $a_i$ for all $i\in I$. As these $n$ vectors are independent, $u$ spans their one-dimensional orthogonal complement. Similarly, $v$ spans the orthogonal complement of the vectors indexed by $J$.

All roots of $f_I$ and $f_J$ are positive. Therefore, for each $r=0,\ldots,n$, the coefficients $u_r$ and $v_r$ are nonzero and have the same sign $(-1)^{n-r}$. Thus $\langle u,v\rangle=\sum_{r=0}^n u_rv_r>0$. In particular, the two orthogonal complements do not contain nonzero orthogonal vectors. Theorem~\ref{thm:realcriterion} shows that the $2n$ points resolve $\RP^n$. Together with the lower bound, this proves the theorem.
\end{proof}

For $n=2$, the theorem gives a simple example: the four vectors $(1,1,1)$, $(1,2,4)$, $(1,3,9)$ and $(1,4,16)$, after normalization, represent a metric basis of $\RP^2$. The proof uses only linear independence and orthogonality; it does not require a topological non-embedding theorem.

We next characterize all metric bases having $2n$ points. The following condition can be checked by ordinary linear algebra.

\begin{corollary}[Metric bases of $\RP^n$]\label{cor:realbases}
Let $A=\{[a_1],\ldots,[a_{2n}]\}$ consist of $2n$ distinct points of $\RP^n$, with unit representatives $a_i$. Then $A$ is a metric basis if and only if the following two conditions hold:
\begin{enumerate}[label=(\roman*)]
\item every $n+1$ vectors among $a_1,\ldots,a_{2n}$ are linearly independent;
\item for every partition $I\sqcup J=\{1,\ldots,2n\}$ with $|I|=|J|=n$, the one-dimensional spaces $\Span\{a_i:i\in I\}^{\perp}$ and $\Span\{a_j:j\in J\}^{\perp}$ are not orthogonal to each other.
\end{enumerate}
\end{corollary}
\begin{proof}
If (i) and (ii) hold, then Theorem~\ref{thm:realcriterion} shows that $A$ resolves $\RP^n$, exactly as in the proof of Theorem~\ref{thm:rpnumber}. Hence it is a metric basis.

Conversely, suppose that $A$ resolves $\RP^n$. If some $n+1$ of the vectors were dependent, there would be a partition $I\sqcup J$ with $|I|=n-1$ and $|J|=n+1$ such that $\Span\{a_j:j\in J\}^{\perp}$ contained a nonzero vector. The other orthogonal complement would have dimension at least $2$. As before, nonzero orthogonal vectors could then be chosen, contradicting Theorem~\ref{thm:realcriterion}. Thus (i) holds. Under (i), both complements in (ii) are one-dimensional. If they were orthogonal, Theorem~\ref{thm:realcriterion} would again imply that $A$ does not resolve $\RP^n$. Hence (ii) holds.
\end{proof}

\begin{corollary}\label{cor:generic}
The ordered $2n$-tuples of projective points that form a metric basis constitute an open dense subset of $(\RP^n)^{2n}$.
\end{corollary}
\begin{proof}
The independence conditions in Corollary~\ref{cor:realbases} require finitely many determinants to be nonzero. Under these conditions, an orthogonal complement of an $n$-element subset is represented, up to a nonzero scalar, by its vector of signed maximal minors. Thus condition (ii) also requires finitely many polynomial expressions in the coordinates of the vectors to be nonzero. These conditions define an open subset.

None of the polynomials is identically zero, since the vectors in~\eqref{eq:moment} satisfy all the conditions simultaneously. The zero set of a nonzero real polynomial has empty interior. Hence the intersection of the finitely many nonvanishing conditions is dense. 

These conditions are invariant under nonzero rescaling of the representatives.
The quotient map from $(\R^{n+1}\setminus\{0\})^{2n}$ onto $(\RP^n)^{2n}$
is open and continuous, so the corresponding set of projective tuples is
open and dense.
\end{proof}

\subsection{Bisectors and local resolving sets}
We now determine the bisectors of the standard real projective space. Unlike the bisectors of the round sphere, they need not be hypersurfaces without singularities.

\begin{theorem}\label{thm:rpbisector}
Let $[p]\ne[q]$ be points of $\RP^n$, where $p,q\in\Sph^n$. Then
\begin{equation}\label{eq:rpbisector}
B([p]\mid[q])=\mathbb P\bigl((p-q)^\perp\bigr)
\cup\mathbb P\bigl((p+q)^\perp\bigr),
\end{equation}
where $\mathbb P(W)$ denotes the set of one-dimensional subspaces of the real vector space $W$.
For $n\geq2$, the two projective hyperplanes meet along a copy of $\RP^{n-2}$. In particular, the bisector is not a topological $(n-1)$-manifold at the points of their intersection.
\end{theorem}
\begin{proof}
Let $[x]\in\RP^n$ and take a unit representative $x$. By~\eqref{eq:rpdist}, the condition $d([x],[p])=d([x],[q])$ is equivalent to $|\langle x,p\rangle|=|\langle x,q\rangle|$. Squaring both sides gives $\langle x,p-q\rangle\langle x,p+q\rangle=0$. Thus $x\in(p-q)^\perp$ or $x\in(p+q)^\perp$, proving~\eqref{eq:rpbisector}.

Since $[p]\ne[q]$, the vectors $p-q$ and $p+q$ are nonzero. They are also orthogonal, because $\|p\|=\|q\|=1$. 
Hence the two hyperplanes are distinct and intersect in a vector subspace
of dimension $n-1$. For $n=1$, the two projectivized hyperplanes are
distinct points. For $n\geq2$, their intersection is a copy of $\RP^{n-2}$.
Write $B$ for their union and let $x$ belong to their intersection.
Suppose that $x$ has an open neighborhood $U$ in $B$ homeomorphic to
an open subset of $\R^{n-1}$. The intersection of $U$ with one of the two projective hyperplanes is an open subset of that hyperplane and hence
an $(n-1)$-manifold. By invariance of domain, its inclusion into $U$
has open image in $U$. However, every neighborhood of $x$ in $U$
contains points of the other hyperplane that do not belong to the first.
This is a contradiction. Thus $B$ is not a topological $(n-1)$-manifold
at any point of the intersection.
\end{proof}

For $n=2$, the bisector is a union of two projective lines meeting at one point. This illustrates that bisectors need not be manifolds, even in connected homogeneous Riemannian spaces.

We now determine the metric dimension of an open ball in $\RP^n$.
Distances on subsets below are always restrictions of the metric
on $\RP^n$, rather than intrinsic path distances in the subset.

\begin{proposition}\label{prop:localball}
Let $n\geq1$, $p\in\RP^n$ and $r>0$.
Then the open metric ball $U=B(p,r)$, equipped with
the restricted projective distance, satisfies
\[
\beta(U)=
\begin{cases}
n+1, & 0<r<\pi/2,\\
2n,  & r\geq\pi/2.
\end{cases}
\]
\end{proposition}

\begin{proof}
Choose a unit representative $p_0$ of $p$.
We first show that the unit representatives of any finite
resolving set of $U$ span $\R^{n+1}$.
Suppose that $A=\{[a_1],\ldots,[a_m]\}$ is a nonempty
resolving set of $U$, and let $W$ be the linear span
of the unit representatives $a_1,\ldots,a_m$.
If $W\ne\R^{n+1}$, we can choose a unit vector
$v\in W^\perp$.
For sufficiently small $t>0$, the two distinct points
$[a_1+tv]$ and $[a_1-tv]$ belong to $U$, since $U$ is open.
The vectors $a_1+tv$ and $a_1-tv$ have equal norms
and equal inner products with every $a_i$.
By~\eqref{eq:rpdist}, the two points have equal distances
to every point of $A$, a contradiction.
Hence $W=\R^{n+1}$.
In particular, $\beta(U)\geq n+1$.

Suppose first that $0<r<\pi/2$.
Represent each point of $U$ by the unique unit vector
$x$ satisfying $\langle x,p_0\rangle>0$.
Choose $\delta>0$ such that $\delta<r$ and
$r+\delta<\pi/2$.
Let $e_1,\ldots,e_n$ be an orthonormal basis of $p_0^\perp$,
and put $a_0=p_0$ and
\[
a_j=(\cos\delta)p_0+(\sin\delta)e_j,
\qquad j=1,\ldots,n.
\]
Then $[a_0],\ldots,[a_n]$ belong to $U$ and their unit
representatives are linearly independent.
For every point $[x]\in U$, the angle between $x$ and
$a_j$ is less than $r+\delta<\pi/2$.
Hence $\langle x,a_j\rangle>0$ for every $j$.

Suppose $[x],[y]\in U$ have equal distances to these points.
By~\eqref{eq:rpdist} and positivity of the inner products,
$\langle x,a_j\rangle=\langle y,a_j\rangle$ for every $j$.
The vectors $a_0,\ldots,a_n$ form a basis of $\R^{n+1}$,
so $x=y$.
This proves $\beta(U)\leq n+1$.
Together with the lower bound, this gives $\beta(U)=n+1$.

Now suppose that $r\geq\pi/2$.
Then $U$ contains every projective point $[x]$ satisfying
$\langle x,p_0\rangle\ne0$.
With respect to an orthonormal basis of $\R^{n+1}$
whose first vector is $p_0$, consider the vectors
in~\eqref{eq:moment}.
Since their first coordinates are nonzero, the corresponding
projective points belong to $U$.
By Theorem~\ref{thm:rpnumber}, these $2n$ points resolve
$\RP^n$ and hence resolve $U$.
Thus $\beta(U)\leq2n$.

It remains to show that $\beta(U)\geq2n$.
Suppose that $A=\{[a_1],\ldots,[a_m]\}$ resolves $U$,
where $m\leq2n-1$, and choose unit representatives $a_i$.
By the assertion proved above, the vectors
$a_1,\ldots,a_m$ span $\R^{n+1}$.
We may therefore choose a basis of $\R^{n+1}$ from these
vectors. Since $p_0\ne0$, at least one of the coordinates
of $p_0$ with respect to this basis is nonzero.
Deleting the corresponding basis vector and relabelling
if necessary, we may assume that $a_1,\ldots,a_n$
are linearly independent and
$p_0\notin\Span\{a_1,\ldots,a_n\}$.

Let $u$ be a unit vector orthogonal to $a_1,\ldots,a_n$.
Then $\langle u,p_0\rangle\ne0$.
Since $m-n\leq n-1$, the space
$\Span\{a_{n+1},\ldots,a_m\}^{\perp}$ has dimension
at least $2$.
Hence we can choose a unit vector $v$ from this space
such that $u\perp v$.

For sufficiently small $t>0$, both $\langle u+tv,p_0\rangle$
and $\langle u-tv,p_0\rangle$ are nonzero.
Thus the two distinct projective points $[u+tv]$ and
$[u-tv]$ belong to $U$.
As in the proof of Theorem~\ref{thm:realcriterion},
these two points have equal distances to every point
of $A$, a contradiction.
Hence $\beta(U)\geq2n$.
Together with the upper bound, this completes the proof.
\end{proof}

\begin{remark}
For $n\geq2$, Proposition~\ref{prop:localball} shows that
the metric dimension of $B(p,r)$ is independent of $r$
as long as $0<r<\pi/2$, and increases from $n+1$ to $2n$
at $r=\pi/2$.
In particular, $B(p,\pi/2)$ is the complement of a
projective hyperplane in $\RP^n$.
Although it is homeomorphic to $\R^n$, its metric dimension
with respect to the restricted projective distance is $2n$,
rather than $n+1$.
\end{remark}

\section{Complex projective spaces}\label{sec:complex}
\subsection{Resolving sets and bisectors}

Recall that a point $[z]\in\CP^n$ is the complex line generated by a
nonzero vector $z\in\C^{n+1}$. Thus $[z]=[w]$ if and only if
$w=\lambda z$ for some nonzero complex number $\lambda$.

Every projective point has a representative of norm one. If $z$ and $w$ are
two unit representatives of the same point, then $w=\lambda z$ and
$1=\|w\|=|\lambda|\|z\|$, so $|\lambda|=1$. Hence
$\lambda=e^{i\theta}$ for some $\theta\in\R$. Conversely, multiplying a
unit vector by $e^{i\theta}$ does not change the line it generates.
Consequently, if $\Sph^{2n+1}=\{z\in\C^{n+1}:z^*z=1\}$ and
$\Sph^1=\{e^{i\theta}:\theta\in\R\}$, then
\[
\CP^n=\Sph^{2n+1}/\Sph^1,
\]
where all the unit vectors of the form $e^{i\theta}z$ are identified.

We shall use two elementary properties of this space. First, $\CP^n$ is
compact: every projective point has a unit representative, so $\CP^n$ is
the image of the compact sphere $\Sph^{2n+1}$ under the continuous map
$z\mapsto[z]$. Second, $\CP^n$ has real dimension $2n$. To see the latter,
consider the points with first coordinate $z_1\neq0$. Each has a unique
representative of the form
\[
[1:b_2:\cdots:b_{n+1}],\qquad b_2,\ldots,b_{n+1}\in\C.
\]
These are $n$ complex coordinates, or $2n$ real coordinates. Similar
coordinate descriptions, obtained by normalizing any nonzero coordinate,
cover $\CP^n$.

In the Fubini--Study distance~\eqref{eq:cpdist}, the absolute value of
the inner product is unchanged by multiplying either unit representative
by a complex number of modulus one.
Since $\arccos$ is strictly decreasing on $[0,1]$, two
points have equal distances to a fixed projective point if and only if
the corresponding absolute inner products are equal.

For a unit vector $z$, put $P_z=zz^*$. This is an $(n+1)\times(n+1)$
Hermitian matrix. For any $x\in\C^{n+1}$,
$P_zx=z(z^*x)$ belongs to the line $[z]$, and $z^*(x-P_zx)=0$.
Thus $P_z$ is the orthogonal projection onto $[z]$. Moreover,
\[
P_{e^{i\theta}z}
=(e^{i\theta}z)(e^{i\theta}z)^*=zz^*=P_z.
\]
It follows that $P_z$ depends only on the projective point $[z]$.
Conversely, the image of $P_z$ is $[z]$, so $P_z=P_w$ implies $[z]=[w]$.
We shall use these matrices to translate equalities of projective
distances into equations from linear algebra.

\begin{lemma}\label{lem:cpbisector}
Let $[z],[w]$ be two different points of $\CP^n$, represented by unit vectors $z,w$. Then
\begin{equation}\label{eq:cpbisector}
B([z],[w])=\big\{[a]\in\CP^n:a^*(zz^*-ww^*)a=0\big\},
\end{equation}
where $a$ may be any nonzero representative of $[a]$.
\end{lemma}
\begin{proof}
Let $[a]\in\CP^n$ and first choose a unit representative $a$. By
\eqref{eq:cpdist}, the equality
$d_{\CP^n}([a],[z])=d_{\CP^n}([a],[w])$ is equivalent to
$|a^*z|=|a^*w|$. Both sides are nonnegative, so this is equivalent to
$|a^*z|^2=|a^*w|^2$. Since
$|a^*z|^2=a^*zz^*a$ and $|a^*w|^2=a^*ww^*a$, we obtain
\[
a^*(zz^*-ww^*)a=0.
\]
If $a$ is replaced by $\lambda a$ with $\lambda\neq0$, then the
left-hand side is multiplied by $|\lambda|^2$, so the equation is
unchanged. It therefore describes a condition on $[a]$, and
\eqref{eq:cpbisector} follows.

\end{proof}

We next describe resolving sets in terms of Hermitian matrices. Recall
that a complex matrix $H$ is Hermitian if $H^*=H$. Its diagonal entries
are real and its eigenvalues are real. Write $\Herm(n+1)$ for the real
vector space of all Hermitian $(n+1)\times(n+1)$ matrices. The diagonal
entries give $n+1$ real parameters, and the entries above the diagonal
give $n(n+1)/2$ complex parameters. Thus
\[
\dim_{\R}\Herm(n+1)=(n+1)+2\frac{n(n+1)}2=(n+1)^2.
\]
Let $\Herm_0(n+1)=\{H\in\Herm(n+1):\tr H=0\}$. The trace condition is
one independent real linear equation, and hence
$\dim_{\R}\Herm_0(n+1)=(n+1)^2-1$.

Let $A=\{[a_1],\ldots,[a_m]\}\subseteq\CP^n$, and choose unit
representatives $a_j$. For $H\in\Herm_0(n+1)$, each number $a_j^*Ha_j$
is real, since it equals its own complex conjugate. We may therefore
define the real linear map

\begin{equation}\label{eq:cplinear}
L_A:\Herm_0(n+1)\longrightarrow\R^m,\qquad
L_A(H)=(a_1^*Ha_1,\ldots,a_m^*Ha_m).
\end{equation}

Its kernel consists of those traceless Hermitian matrices for which all
$m$ numbers $a_j^*Ha_j$ vanish. We also write
$\mathcal R_2=\{H\in\Herm_0(n+1):\rank H\leq2\}$.
The significance of rank two is that a difference $P_z-P_w$ has image
contained in the two-dimensional complex span of $z$ and $w$.

\begin{theorem}\label{thm:cpcriterion}
A subset $A=\{[a_1],\ldots,[a_m]\}$ resolves $\CP^n$ if and only if
\begin{equation}\label{eq:cpcriterion}
\ker L_A\cap\mathcal R_2=\{0\}.
\end{equation}
\end{theorem}
\begin{proof}

Suppose first that $A$ does not resolve $\CP^n$. There are then two
distinct points $[z]$ and $[w]$ having the same distance to every point
of $A$. Choose unit representatives $z,w$ and put $H=P_z-P_w$.
The matrix $H$ is Hermitian, and
$\tr H=\tr P_z-\tr P_w=1-1=0$. Its rank is at most two,
since its image is contained in $\operatorname{span}_{\C}\{z,w\}$.
Moreover, $H\neq0$: otherwise $P_z=P_w$, which would imply
$[z]=[w]$. Finally, Lemma~\ref{lem:cpbisector} gives
$a_j^*Ha_j=0$ for every $j$. Thus
$0\neq H\in\ker L_A\cap\mathcal R_2$.

Conversely, suppose that $\ker L_A\cap\mathcal R_2$ contains a nonzero
matrix $H$. Because $H$ is Hermitian, it has an orthonormal basis of
eigenvectors and all its eigenvalues are real. Since $H$ is nonzero,
traceless and has rank at most two, it cannot have rank one; its two
nonzero eigenvalues must add to zero. They are therefore $\lambda$ and
$-\lambda$ for some $\lambda>0$. Let $u,v$ be corresponding orthogonal
unit eigenvectors. The spectral theorem gives
\[
H=\lambda(uu^*-vv^*).
\]
As $H\in\ker L_A$, we have
\[
0=a_j^*Ha_j
=\lambda\big(|a_j^*u|^2-|a_j^*v|^2\big)
\qquad(j=1,\ldots,m).
\]
Thus $|a_j^*u|=|a_j^*v|$ for every $j$. By
\eqref{eq:cpdist}, the points $[u]$ and $[v]$ have equal distances to
all points of $A$. But $u$ and $v$ are orthogonal, so $[u]\neq[v]$.
Consequently $A$ does not resolve $\CP^n$. This proves both directions.

\end{proof}

\subsection{Bounds for the metric dimension}

Theorem~\ref{thm:cpcriterion} turns the problem of finding resolving
sets into a problem about matrices. We shall use it to show that
$4n-1$ projective points are sufficient. 
In fact, the resolving tuples of this size form an open dense subset of
the parameter space.

\begin{theorem}\label{thm:cpupper}
For every positive integer $n$, $\beta(\CP^n)\leq4n-1$. Moreover, the $(4n-1)$-tuples that resolve $\CP^n$ form an open dense subset of $(\CP^n)^{4n-1}$.
\end{theorem}
\begin{proof}

We first identify the matrices that could prevent an $m$-tuple from
resolving $\CP^n$. Let
\[
\mathcal D=\{uu^*-vv^*:u,v\in\C^{n+1},\
\|u\|=\|v\|=1,\ u^*v=0\}.
\]
In the proof of Theorem~\ref{thm:cpcriterion}, every nonzero matrix in
$\mathcal R_2$ was shown to be a positive multiple of an element of
$\mathcal D$. Since multiplying a matrix by a nonzero constant does not
change the equations $a_j^*Ha_j=0$, it follows that an $m$-tuple
$([a_1],\ldots,[a_m])$ fails to resolve $\CP^n$ if and only if
there exists $H\in\mathcal D$ such that $a_j^*Ha_j=0$ for all $j$.

A subset of a real Euclidean space is called \emph{semialgebraic} if
it can be described by a finite Boolean combination of polynomial
equalities and inequalities. We use the standard dimension properties
of semialgebraic sets; see~\cite[Sections~2.8 and~9.3]{BCR}.
Via the map $[a]\mapsto P_a=aa^*$ for unit representatives, we identify
$\CP^n$ with the space of rank-one orthogonal projections. By the
spectral theorem, these matrices are characterized by
$P_a^*=P_a$, $P_a^2=P_a$ and $\tr P_a=1$.
Similarly, the matrices in $\mathcal D$ are characterized by
\[
H^*=H,\qquad H^3=H,\qquad \tr H=0,\qquad \tr(H^2)=2.
\]
Indeed, every element of $\mathcal D$ satisfies these equations.
Conversely, the first two equations force the eigenvalues of $H$ to
belong to $\{-1,0,1\}$; the last two imply that exactly two eigenvalues
are nonzero, namely $1$ and $-1$. The spectral theorem then gives
$H=uu^*-vv^*$ for orthogonal unit eigenvectors $u,v$.
All of these conditions are polynomial in the real and imaginary parts
of the entries. Thus $\CP^n$ (in its projection-matrix realization) and
$\mathcal D$ are semialgebraic sets.

We now determine the number of real parameters needed to specify
$H\in\mathcal D$. If $H=uu^*-vv^*$, then $Hu=u$ and $Hv=-v$,
and $H$ vanishes on the orthogonal complement of
$\operatorname{span}_{\C}\{u,v\}$. Thus $[u]$ and $[v]$ are precisely
the eigenspaces corresponding to the eigenvalues $1$ and $-1$.
In particular, $H$ determines the \emph{ordered} pair $([u],[v])$.
Conversely, the line $[u]$ uniquely determines its orthogonal
projection $uu^*$, independently of the chosen unit representative,
and similarly for $[v]$. Hence the ordered pair of orthogonal lines
determines $H$ uniquely.

The first line $[u]$ can be any point of $\CP^n$, and therefore has
$2n$ real parameters. Once $[u]$ is fixed, the orthogonal complement
$u^\perp$ is an $n$-dimensional complex vector space. The line $[v]$
can be any complex line in $u^\perp$, so these choices form a copy of
$\CP^{n-1}$, of real dimension $2(n-1)$. 
The projection onto the first line is a semialgebraic surjection,
since the projection matrix of $[u]$ is $(H^2+H)/2$.
Its fibers all have dimension $2(n-1)$. The constant-fiber dimension
formula for semialgebraic maps therefore gives
\[
\dim_{\R}\mathcal D=2n+2(n-1)=4n-2.
\]
The set $\mathcal D$ is also compact: it is the continuous image of
the closed subset of $\Sph^{2n+1}\times\Sph^{2n+1}$ consisting of
orthogonal pairs of unit vectors.

For each $H\in\mathcal D$, consider
\[
Z_H=\{[a]\in\CP^n:a^*Ha=0\}.
\]
This is the set of projective points that satisfy the equality
associated with $H$. We shall compute its real dimension explicitly.
By the spectral theorem, there is an orthonormal basis in which
$H=\operatorname{diag}(1,-1,0,\ldots,0)$. In the corresponding
coordinates, the equation defining $Z_H$ is
\[
|a_1|^2=|a_2|^2.
\]
There are two possibilities. If $a_1\neq0$, then $a_2\neq0$ as well.
Dividing all coordinates by $a_1$, the projective point has the unique
form
\[
[1:b_2:b_3:\cdots:b_{n+1}],\qquad |b_2|=1.
\]
Thus $b_2$ ranges over the circle $\Sph^1$, while
$b_3,\ldots,b_{n+1}$ may be arbitrary complex numbers. This part
of $Z_H$ is therefore identified with $\Sph^1\times\C^{n-1}$,
which has real dimension $1+2(n-1)=2n-1$.
If $a_1=0$, the defining equation also forces $a_2=0$. For $n\geq2$
the remaining points form a copy of $\CP^{n-2}$, of real dimension
$2n-4$; for $n=1$ there are no such points. Since the dimension of
a finite union of semialgebraic sets is the largest of the dimensions
of its pieces, we obtain
\begin{equation}\label{eq:cpzdim}
\dim_{\R}Z_H=2n-1\qquad(H\in\mathcal D).
\end{equation}
We next count the parameters of the $m$-tuples that fail to resolve
$\CP^n$. Consider the set
\[
\mathcal I_m=
\big\{(H,[a_1],\ldots,[a_m])\in\mathcal D\times(\CP^n)^m:
[a_j]\in Z_H\text{ for all }j\big\}.
\]
In the projection-matrix realization, the equations $a_j^*Ha_j=0$
become $\tr(HP_{a_j})=0$. Hence $\mathcal I_m$ is semialgebraic.
For a fixed matrix $H$, the possible points $[a_1],\ldots,[a_m]$
range independently over $Z_H$, so the corresponding 
fiber of
$\mathcal I_m$ is $Z_H^m$, of real dimension $m(2n-1)$.
The matrix $H$ itself has $4n-2$ real parameters.
The standard fiber-dimension inequality states that the dimension of
a semialgebraic family is at most the dimension of its parameter space
plus the largest dimension of its fibers. Applying it to the projection
$\mathcal I_m\to\mathcal D$ (see~\cite[Sections~2.8 and~9.3]{BCR}), we obtain
\begin{equation}\label{eq:cpincdim}
\dim_{\R}\mathcal I_m\leq(4n-2)+m(2n-1).
\end{equation}

Let $\mathcal B_m$ be the image of $\mathcal I_m$ under the projection
which forgets $H$ and keeps only $([a_1],\ldots,[a_m])$.
By the first paragraph of this proof, $\mathcal B_m$ is exactly the
set of $m$-tuples that do not resolve $\CP^n$. Two further standard
properties of semialgebraic sets will be used: their projections are
semialgebraic and do not increase dimension, and a semialgebraic subset
of smaller dimension than its ambient manifold has empty interior
(see~\cite[Sections~2.2 and~2.8]{BCR}).
Consequently, by \eqref{eq:cpincdim},
\[
\dim_{\R}\mathcal B_m
\leq\dim_{\R}\mathcal I_m
\leq(4n-2)+m(2n-1).
\]
Now let $m=4n-1$. Since $(\CP^n)^m$ has real dimension $2nm$,
we obtain
\[
\dim_{\R}\mathcal B_m
\leq 2nm-1
<2nm=\dim_{\R}(\CP^n)^m.
\]
Thus $\mathcal B_m$ has empty interior in $(\CP^n)^m$.

Finally, $\mathcal B_m$ is closed. Indeed, $\mathcal D$ and
$(\CP^n)^m$ are compact and the conditions
$\tr(HP_{a_j})=0$ are closed conditions. Therefore
$\mathcal I_m$ is compact, and its projection $\mathcal B_m$ is
compact and hence closed. It follows that
$(\CP^n)^m\setminus\mathcal B_m$ is open and dense.
Every $m$-tuple in this complement resolves $\CP^n$.
Hence $\beta(\CP^n)\leq4n-1$, as required.

\end{proof}

We now turn to the lower bound. Unlike the preceding upper bound,
it uses a known topological result. Let $\alpha(n)$ be the number of
ones in the binary expansion of the positive integer $n$. For example,
$\alpha(6)=2$, since $6$ has binary expansion $110$.
We shall use the following consequence of
\cite[Theorem~6]{HMW}: if $m$ real-valued functions of the form
$P\mapsto\tr(M_jP)$, with $M_j$ Hermitian, distinguish all rank-one
orthogonal projections $P$ on $\C^{n+1}$, then
\[
m>4n-2\alpha(n).
\]
This inequality is obtained from non-embedding results for complex
projective spaces.

\begin{theorem}\label{thm:cpbounds}
For every positive integer $n$,
\begin{equation}\label{eq:cpbounds}
4n-2\alpha(n)+1\leq\beta(\CP^n)\leq4n-1.
\end{equation}
\end{theorem}
\begin{proof}

Let $A=\{[a_1],\ldots,[a_m]\}$ resolve $\CP^n$, and choose
unit representatives $a_j$. For a unit vector $z$, consider the
$m$ real numbers $|a_j^*z|^2$. They depend only on $[z]$, because
multiplying $z$ by $e^{i\theta}$ does not change their values.
Moreover, these numbers distinguish different projective points:
if two unit vectors $z,w$ satisfy
$|a_j^*z|^2=|a_j^*w|^2$ for every $j$, then their distances to
all points of $A$ are equal by \eqref{eq:cpdist}, and hence
$[z]=[w]$ because $A$ resolves $\CP^n$.

Writing $P_z=zz^*$ and $M_j=P_{a_j}=a_ja_j^*$, we have
\[
|a_j^*z|^2=\tr(M_jP_z).
\]
Thus the $m$ Hermitian matrices $M_j$ distinguish all rank-one
orthogonal projections. The quoted lower bound from
\cite[Theorem~6]{HMW} applies with $d=n+1$, and gives
$m>4n-2\alpha(n)$. Since $m$ is an integer,
$m\geq4n-2\alpha(n)+1$. The upper bound was proved in
Theorem~\ref{thm:cpupper}, and the result follows.

\end{proof}

\begin{corollary}\label{cor:cppowers}
Let $r\geq0$ be an integer. Then
\[
\beta(\CP^{2^r})=4\cdot2^r-1.
\]
\end{corollary}
\begin{proof}

The binary expansion of $2^r$ contains exactly one $1$, so
$\alpha(2^r)=1$. Substituting $n=2^r$ into
Theorem~\ref{thm:cpbounds} makes the lower and upper bounds equal:
\[
4\cdot2^r-1\leq\beta(\CP^{2^r})\leq4\cdot2^r-1.
\]
This proves the formula.

\end{proof}

\section{Comparison with earlier results}\label{sec:corrections}

In \emph{The metric dimension of geometric spaces}~\cite{HM14},
Theorem 3.6 asserts that an $n$-dimensional geometric space has
metric dimension $n+1$, and Corollary 3.7 gives the same value
for a connected homogeneous Riemannian manifold. 
With their standard metrics, $\RP^n$ and $\CP^n$ are connected homogeneous
Riemannian manifolds of real dimensions $n$ and $2n$, respectively.
For $n\geq2$, both provide counterexamples to the latter statement.

\begin{corollary}\label{cor:comparison}
For every integer $n\geq2$,
\[
\beta(\RP^n)=2n>n+1,\qquad
\beta(\CP^n)\geq4n-2\alpha(n)+1>2n+1.
\]
\end{corollary}
\begin{proof}
This follows from Theorems~\ref{thm:rpnumber}
and~\ref{thm:cpbounds}, since $\alpha(n)<n$ for $n\geq2$.
\end{proof}

Thus homogeneity and manifold dimension alone do not
determine the metric dimension.

Lemma 3.5 of~\cite{HM14} describes the components of
bisectors as geometric spaces of codimension one.
However, by Theorem~\ref{thm:rpbisector}, a bisector in
$\RP^n$ for $n\geq2$ is the union of two projective
hyperplanes meeting along $\RP^{n-2}$. It is connected
but is not a manifold along this intersection.
Thus the description in Lemma 3.5 requires additional
geometric assumptions.

Since $\RP^n$ is a complete spherical manifold,
Theorem~\ref{thm:rpnumber} also contradicts Corollary~3.3 of~\cite{HM15}
for $n\geq2$. Moreover, Proposition~\ref{prop:localball} shows that
$B(p,\pi/2)$ has metric dimension $2n$ with the restricted distance,
providing a counterexample to Theorem~3.2 of~\cite{HM15}.

In \emph{On metric orbit spaces and metric dimension}~\cite{Hey16},
Theorem 3.3 asserts that $\beta(X/\Gamma)\leq\beta(X)$
for a properly discontinuous isometric action.
The antipodal action of $\{\pm1\}$ on $\Sph^n$ is free,
properly discontinuous and isometric. However, for $n\geq2$,
\[
\beta(\Sph^n/\{\pm1\})=\beta(\RP^n)=2n
>n+1=\beta(\Sph^n).
\]

\section{Concluding remarks}

We have determined the metric dimension of real projective
spaces, constructed explicit metric bases, and characterized
their resolving sets and bisectors. For complex projective
spaces, the Hermitian matrix criterion, together with a known
topological obstruction from pure-state tomography and a
dimension argument, yields the bounds
$4n-2\alpha(n)+1\leq\beta(\CP^n)\leq4n-1$,
which coincide when $n$ is a power of two.

These results illustrate the importance of global distance
functions in determining metric dimension. Determining
$\beta(\CP^n)$ when the bounds do not coincide and studying
metric bases for other compact homogeneous spaces remain
natural problems, for which phase retrieval may provide
useful methods.

\end{document}